\documentclass[11pt,twoside,leqno,a4paper]{article}

\usepackage{amsmath,amssymb,amsthm}
\usepackage{mathrsfs}
\usepackage{indentfirst}
\usepackage{color}
\usepackage{txfonts}
\usepackage[unicode,hidelinks]{hyperref}
\usepackage{bookmark}
\hypersetup{
  pdftitle={Two Questions of Kova\v{c} on the Boundedness of Maximal Operators},
  pdfauthor={Hongchao Jia and Xianjie Yan},
  pdfsubject={Maz'ya's Problem 20 and two questions of Kova\v{c}},
  pdfkeywords={sharp maximal function, maximal operator, translation-invariant Banach space, Banach function lattice}
}

\allowdisplaybreaks[1]
\newtheorem{theorem}{Theorem}[section]
\newtheorem{lemma}[theorem]{Lemma}

\newtheorem{proposition}[theorem]{Proposition}

\theoremstyle{definition}
\newtheorem{remark}[theorem]{Remark}

\numberwithin{equation}{section}

\newcommand{\Rn}{\mathbb R^n}
\newcommand{\ComplexField}{\mathbb C}
\newcommand{\one}{\mathbf 1}
\newcommand{\Ms}{M^\sharp}
\newcommand{\Md}{M^\diamond}
\newcommand{\unorm}[1]{\lVert #1\rVert_\infty}
\newcommand{\avg}[2]{\left\langle #2\right\rangle_{#1}}
\newcommand{\eps}{\varepsilon}
\DeclareMathOperator{\BUC}{BUC}
\DeclareMathOperator{\dist}{dist}
\DeclareMathOperator{\sgn}{sgn}
\DeclareMathOperator{\spn}{span}
\newcommand{\Om}{\Omega}
\newcommand{\E}{\mathbb E}
\newcommand{\norm}[1]{\lVert #1\rVert_X}
\DeclareMathOperator{\diam}{diam}

\begin{document}

\title{\Large\bfseries Two Questions of Kova\v{c} on the Boundedness of Maximal Operators%
  \footnotetext{\hspace{-0.35cm}2020 \textit{Mathematics Subject Classification}.
  Primary 42B25. Secondary 42B35, 46E30.
  \endgraf\textit{Key words and phrases.} Maz'ya--Shaposhnikova maximal operator,
  sharp maximal function, Hardy--Littlewood maximal operator,
  Banach function lattice, translation-invariant Banach space.}}
\author{Hongchao Jia and Xianjie Yan\thanks{Corresponding author, E-mail:
\href{mailto:xianjieyan@henu.edu.cn}{\texttt{xianjieyan@henu.edu.cn}}
/{\color{red}{December 28, 2026}}/Final version.}}
\date{}
\maketitle

\vspace{-0.8cm}
\begin{center}
\begin{minipage}{13cm}
{\small\textbf{Abstract}\quad
Let $n\in\mathbb{N}$ and let $X\subset L^1_{\mathrm{loc}}(\Rn)$ be a
Banach function lattice. In this article, the authors prove that the
boundedness on $X$ of the Maz'ya--Shaposhnikova maximal operator
$\Md$ implies that of the Hardy--Littlewood maximal operator $M$.
Consequently, $\Md$, the Fefferman--Stein sharp maximal operator
$\Ms$ and $M$ are bounded simultaneously on $X$. The proof uses
finite averages over signs and an iteration on the level sets of $Mf$.
It requires neither the Fatou property nor translation invariance of $X$.
The authors also construct a translation-invariant closed subspace of
the bounded uniformly continuous functions on $\Rn$ on which $\Ms$ is
bounded with best constant $1$, whereas $\Md$ fails to preserve the
space. For each input, the authors determine the exact uniform distance
of its image under $\Md$ from this subspace. These results answer two
questions raised by Kova\v{c} in connection with Problem~20 of Maz'ya.\par}
\end{minipage}
\end{center}
\vspace{0.2cm}

\section{Introduction}\label{sec:intro}

In their study of sharp pointwise interpolation inequalities for derivatives,
Maz'ya and Shaposhnikova \cite{MS} introduced a maximal operator
associated with an odd vector-valued kernel. Maz'ya
\cite[Section~4.7, Problem~20]{Mazya} asked whether boundedness on a Banach
space can distinguish this operator from the sharp maximal operator
of Fefferman and Stein \cite{FS}.

Let $n\in\mathbb N$ and $B_r(x):=\{y\in\Rn:|y-x|<r\}$ for all
$x\in\Rn$ and $r\in(0,\infty)$. For any $g\in L^1_{\mathrm{loc}}(\Rn)$
and any ball $B$, let
\begin{align*}
  g_B:=\avg{B}{g}:=\frac1{|B|}\int_B g(y)\,dy,\qquad
  T_rg(x):=\frac1{|B_r(x)|}\int_{B_r(x)}
      \frac{y-x}{|y-x|}g(y)\,dy .
\end{align*}
The kernel is set equal to zero at $y=x$. Throughout this article,
$|\cdot|$ denotes Lebesgue measure for measurable sets and the Euclidean
norm for vectors. As in Kova\v{c} \cite{Kovac}, we use centered balls.
The Maz'ya--Shaposhnikova maximal operator, the Fefferman--Stein sharp
maximal operator and the Hardy--Littlewood maximal operator are given,
respectively, by
\begin{equation}\label{eq:operators}
 \Md g(x):=\sup_{r>0}|T_rg(x)|,\quad
 \Ms g(x):=\sup_{r>0}\avg{B_r(x)}{|g-g_{B_r(x)}|},\quad
 Mg(x):=\sup_{r>0}\avg{B_r(x)}{|g|}.
\end{equation}
For each $x$, the averages in \eqref{eq:operators} depend continuously
on $r>0$ by local integrability. Thus positive rational radii suffice
in the suprema and the three maximal functions are measurable.
By oddness we may subtract $g_{B_r(x)}$ from $g$ in $T_rg(x)$.
From this and the triangle inequality we deduce that
\begin{equation}\label{eq:dom}
  \Md g(x)\le\Ms g(x)\le 2Mg(x).
\end{equation}

Recently, Kova\v{c} \cite[Theorem~1 and Proposition~7]{Kovac} answered
Maz'ya's question affirmatively. By combining an inhomogeneous
Littlewood--Paley decomposition with the $L^2$ norm, he constructed a
translation-invariant Banach space on which $\Md$ is bounded and
$\Ms$ fails to map the space into itself. He then raised two further
questions \cite[p.~4]{Kovac}.
\begin{enumerate}
\item[(i)] Does there exist a translation-invariant Banach function
lattice in $L^1_{\mathrm{loc}}(\Rn)$ on which $\Md$ is bounded and
$\Ms$ is unbounded?
\item[(ii)] Does there exist a translation-invariant Banach space
in $L^1_{\mathrm{loc}}(\Rn)$ on which $\Ms$ is bounded and
$\Md$ is unbounded?
\end{enumerate}
In this article, we give a negative answer to the first question and
an affirmative answer to the second one.

We say that an operator $T$ is bounded on $X$ if $Tg\in X$ and
$\|Tg\|_X\le C\|g\|_X$ for every $g\in X$, with $C$ independent of $g$.
By a Banach function lattice we mean a Banach space of equivalence
classes of measurable functions with the following ideal property.
Whenever $g\in X$ and $h$ is measurable with $|h|\le |g|$ almost
everywhere, one has $h\in X$ and $\norm h\le\norm g$. We refer the
reader to Lorist and Nieraeth \cite{LN} for a discussion of the ideal
and Fatou properties. We impose no additional condition on the support
of the lattice.

By \eqref{eq:dom}, boundedness of $M$ on a Banach function lattice
implies that of $\Ms$, which in turn implies that of $\Md$.
Our main result gives the converse implication.

\flushbottom
\begin{theorem}\label{main}
Let $n\in\mathbb N$ and let $X\subset L^1_{\mathrm{loc}}(\Rn)$ be a
Banach function lattice. Assume that $\Md$ is bounded on $X$ with
$\norm{\Md g}\le K\norm g$ for all $g\in X$. Then there exists a
positive constant $C_n$, depending only on $n$, such that
\begin{equation}\label{eq:main-bound}
  \norm{Mg}\le C_n(1+K)^5\norm g\qquad\text{for all }g\in X.
\end{equation}
Consequently, the boundedness of any one of $\Md$, $\Ms$ and $M$ on
$X$ is equivalent to that of the other two.
\end{theorem}

We compare Theorem~\ref{main} with some results on the boundedness
of non-degenerate operators. Let $X'$ denote the
associate space of $X$. Suppose that $X$ has the Fatou property and
is $p$-convex and $q$-concave for some $1<p,q<\infty$.
Under these assumptions,
Rutsky \cite{Rutsky,RutskyCorr} proved that the boundedness of a
suitably non-degenerate Calder\'on--Zygmund operator on $X$ implies
the boundedness of $M$ on both $X$ and $X'$. For an order-continuous
Banach function space with the Fatou property, Nieraeth
\cite[Theorems~1.2 and~A]{Nieraeth} obtained the same implication
from the boundedness of a single non-degenerate linear operator.
In our setting, each $T_r$ is linear, but the radius needed to
estimate an average depends on the ball. Taking the supremum of
$|T_r g|$ over these radii gives the sublinear operator $\Md$.

In general, boundedness of $\Md$ on $X$ alone does not imply
boundedness of $M$ on $X'$, as the example $X=L^\infty(\Rn)$
and $X'=L^1(\Rn)$ shows. Assuming that $M$ is bounded on a Banach function space $X$,
Lerner characterized the boundedness of $M$ on $X'$ in terms of
the Fefferman--Stein inequality for the sharp function
\cite{LernerFS} and, subsequently, in terms of local maximal
operators \cite[Theorem~1.4]{LernerNote}.
For $s$-concave Banach function spaces with $1<s<\infty$, Lerner
\cite[Theorem~1.3 and Corollary~1.4]{LernerDual} proved that the
boundedness of $M$ on $X$ implies its boundedness on $X'$.
Consequently, if $X$ is an $s$-concave Banach function space in the
sense of \cite{LernerDual} and $X\subset L^1_{\mathrm{loc}}(\Rn)$,
then the boundedness of $\Md$ on $X$ implies that of $M$ on $X'$
by Theorem~\ref{main}. The Hardy--Littlewood maximal operators defined using
centered balls and cubes containing the point are pointwise comparable.

Notice that Theorem~\ref{main} does not require translation invariance
or the Fatou property. The difficulty in recovering $M$ from $\Md$
is that $T_r$ annihilates constants at every radius. For one ball
the ideal property allows us to choose the sign of the input to
prevent cancellation in a prescribed direction. For many balls
the sign choices can conflict. We show that if at most $N$ input sets
overlap at any point, a finite average over signs recovers the relevant
averages with a loss of order $\sqrt N$. Iteration then compensates
for this loss by counting the intermediate levels between the input
and the output.

We describe more precisely how the exponent in \eqref{eq:main-bound}
arises. For $f\ge0$, we group the contributions to an average of $f$
according to the number of levels of $Mf$ separating the points of
integration from the center of the ball. For gaps between $N$ and
$2N-1$, three iterations on Whitney cubes count at least $N^3/6$
chains of intermediate levels. A fourth application of the sign
estimate transfers the resulting integral to a subset of a doubled
ball. The four estimates together cost at most $C_n K^4 N^2$ in
norm. Dividing by $N^3$ leaves a factor $1/N$, which is summable
over dyadic $N$. One final application of $\Md$ yields the pointwise
bound on the whole level set and accounts for the fifth power of $K$.

For the second question, \eqref{eq:dom} already excludes spaces with
the ideal property. Let $E:=\BUC(\Rn)$ denote the space of bounded
uniformly continuous complex-valued functions on $\Rn$, equipped with
the uniform norm. Let $Y:=C_0(\Rn)$ be its closed subspace of continuous
functions vanishing at infinity. We identify continuous functions with
their almost everywhere equivalence classes. For $v\in E$ and a subspace
$Z$ of $E$, put
\begin{align*}
  \dist_\infty(v,Z):=\inf_{w\in Z}\unorm{v-w},\qquad
  c_n:=\frac1{|B_1(0)|}\int_{B_1(0)}\frac{|z_1|}{|z|}\,dz>0.
\end{align*}
Hereafter $\one$ denotes the constant function with value $1$.

\raggedbottom
\begin{theorem}\label{thm:reverse}
Let $n\in\mathbb{N}$. Then there exists a real-valued radial function
$f\in E$ with $\unorm f=1$ such that
\begin{align*}
  Z:=Y\oplus\spn\{\one,f\},\qquad \|g\|_Z:=\unorm g,
\end{align*}
is a closed subspace of $E$ on which translations form a strongly continuous
group of isometries. Moreover, for any $g=a\one+bf+u\in Z$, where
$a,b\in\ComplexField$ and $u\in Y$, the following assertions hold.
\begin{enumerate}
  \item[(i)] $\Ms f\equiv 1$ and
  \begin{align}\label{eq:sharp}
    \Ms g-|b|\one\in Y\quad\text{and}\quad \|\Ms g\|_Z\le \|g\|_Z.
  \end{align}
  The constant $1$ in \eqref{eq:sharp} is the best possible.
  \item[(ii)] One has
  \begin{align}\label{eq:distance}
    \dist_\infty(\Md g,Z)=\frac{c_n}{2}|b|.
  \end{align}
  In particular, $\Md f\notin Z$.
\end{enumerate}
\end{theorem}

\begin{remark}\label{rem:invariance}
By Lemma~\ref{lem:stability} below, $\Md g\in E$. Since $Z$ is closed
in $E$ and $c_n>0$, it follows from \eqref{eq:distance} that
$\Md g\in Z$ if and only if $b=0$. On the other hand, by \eqref{eq:dom}
and \eqref{eq:sharp}, $\unorm{\Md g}\le\|g\|_Z$ for any $g\in Z$.
Thus the failure of boundedness of $\Md$ on $Z$ is due to the failure
of $\Md$ to preserve $Z$.
\end{remark}

The space in Theorem~\ref{thm:reverse} is continuously embedded in
$L^1_{\mathrm{loc}}(\Rn)$ since its norm is the uniform norm.
Its elements are determined modulo $Y$ by two coefficients. The
generator $f$ alternates between $1$ and $-1$ on concentric annuli.
For each fixed center, suitable large balls have almost equal volumes
of the two signs. In contrast, the odd kernel distinguishes centers
deep inside the annuli from centers on the intervening spheres.
Three sequences of such centers suffice to compute \eqref{eq:distance}.

The remainder of this article is organized as follows.
In Section~\ref{fatou}, we establish the sign estimate and give a short
proof of the boundedness implication under the Fatou property.
In Section~\ref{signs}, we obtain a simultaneous estimate for countable
families of balls and cubes. In Section~\ref{levels}, we apply this
estimate to the level sets of $Mf$ and obtain a lower bound for an
integral on each selected ball. In Section~\ref{last}, we use functions
of integral zero to deduce a pointwise bound on the full level sets
and complete the proof of Theorem~\ref{main}. We also discuss the
norm used in \cite{Kovac}. Finally, in Section~\ref{reverse}, we
establish Theorem~\ref{thm:reverse}.

At the end of this section, we make some conventions on notation.
Let $\mathbb N:=\{1,2,\ldots\}$ and $\mathbb Z_+:=\mathbb N\cup\{0\}$.
We write $\one_F$ for the characteristic function of a measurable set
$F$ and $\tau_h g(x):=g(x+h)$ for $x,h\in\Rn$. The symbol $\lambda Q$
denotes the concentric dilation of a ball or cube $Q$ by the factor
$\lambda>0$. All cubes have sides parallel to the coordinate axes.
We write $P\lesssim Q$ if $P\le C Q$ for a constant $C>0$ independent
of the main parameters, and $P\sim Q$ if $P\lesssim Q\lesssim P$.
In the proof of Theorem~\ref{main}, unspecified constants depend only
on $n$. We set $\sgn(0):=0$.

\section{Finite Families of Cubes and the Fatou Property}\label{fatou}

Throughout Sections~\ref{fatou}--\ref{last}, let $X$ and $K$ be as
in Theorem~\ref{main}. It suffices to consider $0\le f\in X$, since
$Mg=M(|g|)$ and $\norm{|g|}=\norm g$.
We first prove a sign estimate which will also be used in the absence
of the Fatou property. All expectations below are finite averages
over independent symmetric signs taking the values $1$ and $-1$.

\begin{lemma}\label{lem:sign}
Let $u_1,\ldots,u_m$ be measurable functions taking values in
$\{-1,0,1\}$ and satisfying $\sum_{\nu=1}^m|u_\nu|\le N$ a.e.,
where $N\in\mathbb N$. Then, for any $h\in X$, there exists
$0\le H\in X$ such that
\begin{equation}\label{eq:sign}
  \max_{1\le\nu\le m}\Md(hu_\nu)\le H\quad\text{a.e.},
  \qquad \norm H\le\sqrt{3N}\,K\norm h .
\end{equation}
\end{lemma}

\begin{proof}
Let $\epsilon_1,\ldots,\epsilon_m,\eta_1,\ldots,\eta_N$ be independent
signs. Modifying the $u_\nu$ on a null set if necessary, put
$p(y)=\sum_\nu|u_\nu(y)|\le N$ and
\begin{align*}
 \sigma(y):=\sgn\left(\sum_{\nu=1}^m\epsilon_\nu u_\nu(y)
                 +\sum_{\ell=1}^{N-p(y)}\eta_\ell\right).
\end{align*}
For each $y$, the argument of $\sgn$ is a sum of exactly $N$
independent signs. Let $S$ be the sum of $N$ independent symmetric
signs and put $b_N:=\E|S|/N$. By permutation symmetry, the
correlations of the $N$ summands with the sign of their sum coincide.
Their sum equals $\E|S|$. If $u_\nu(y)=0$, $\epsilon_\nu$ is
independent of $\sigma(y)$. Consequently,
\begin{equation}\label{majority}
 \E[\epsilon_\nu\sigma(y)]=b_N u_\nu(y).
\end{equation}
Moreover, expanding the second and fourth powers and using independence,
we obtain $\E S^2=N$ and $\E S^4=N+6\binom N2=3N^2-2N$.
By H\"older's inequality,
\begin{align*}
 N=\E|S|^2\le(\E|S|)^{2/3}(\E|S|^4)^{1/3}
             \le(\E|S|)^{2/3}(3N^2)^{1/3}.
\end{align*}
It follows that $b_N\ge(3N)^{-1/2}$. Set
$H:=b_N^{-1}\E\Md(\sigma h)$. By the ideal property, $\norm{\sigma h}$
is at most $\norm h$ for each choice of signs. Thus
$\norm H\le b_N^{-1}K\norm h$. For each $x$ and $r>0$, linearity
of $T_r$ and \eqref{majority} give
\begin{align*}
 b_N|T_r(hu_\nu)(x)|
   &=|\E[\epsilon_\nu T_r(h\sigma)(x)]|
     \le\E|T_r(h\sigma)(x)|\le b_N H(x).
\end{align*}
Taking the supremum over $r$ proves \eqref{eq:sign}.
\end{proof}

We first consider a single cube $Q$ of side length $\ell$.
We adapt the translated cube argument from the proof of
\cite[Proposition~3.4]{Nieraeth} to $\Md$.
Let $e_1$ be the first coordinate vector. If
$x\in Q\pm 3\ell e_1$ and $y\in Q$, then
$|y_1-x_1|\ge 2\ell$ and $|y-x|\le (3+\sqrt n)\ell$. For either
translate the first component of the kernel has constant sign.
Taking $r=(4+\sqrt n)\ell$ gives
$\Md(f\one_Q)(x)\gtrsim\avg{Q}{f}$ for $f\ge0$.
Applying this estimate again, with the translated cube in place of
$Q$ and the opposite translation, gives
\begin{align*}
 \avg{Q}{f}\one_Q\lesssim
 \Md\bigl(\one_{Q+3\ell e_1}\Md(f\one_Q)\bigr).
\end{align*}
Thus each averaging operator has norm at most $C_n K^2$ on $X$.
To estimate $Mf$, we need a single bound for the supremum over a family of cubes.

In the following lemma, the sets $F_Q$ describe the input.
The pairwise disjoint sets $E_Q$ allow a second application of
Lemma~\ref{lem:sign} to recover the estimate on all of $Q$.

\begin{lemma}\label{finite}
Let $\mathcal S$ be a finite collection of axis-parallel cubes,
let $F_Q\subset Q$ be measurable,
and suppose that the cubes admit pairwise disjoint measurable sets
$E_Q\subset Q$ with $|E_Q|\ge 7|Q|/8$. If $\sum_{Q\in\mathcal S}\one_{F_Q}\le N$ a.e., where $N\ge1$ is an
integer, then
\begin{align*}
 \left\|\sup_{Q\in\mathcal S}\one_Q
       \frac{1}{|Q|}\int_{F_Q} f\right\|_X
 \lesssim (K+K^2)\sqrt N\,\norm f .
\end{align*}
\end{lemma}
\begin{proof}
For each $Q$, retain the half of $F_Q$ cut out by the coordinate
bisector perpendicular to $e_1$ that carries more $f$-mass (either
one in case of equality). Denote the retained set by $F'_Q$, so
$\int_{F'_Q}f\ge\frac12\int_{F_Q}f$. By Lemma~\ref{lem:sign} with
$u_Q=\one_{F'_Q}$ there is a single $H\ge0$ that dominates
$\Md(f\one_{F'_Q})$ for all $Q$ and satisfies
$\norm H\le\sqrt{3N}K\norm f$.

For a fixed cube $Q$ of side length $s$, let $\xi_Q$ be its first
coordinate translated, divided by $s$ and, if necessary, reflected
so that $\xi_Q(Q)\subset[0,1]$ and $\xi_Q(F'_Q)\subset[0,1/2]$.
For $x\in Q$ with $\xi_Q(x)\ge5/8$ and $y\in F'_Q$, we have
$|y_1-x_1|\ge s/8$ and $|y-x|\le\sqrt n\,s$.
The first component of the kernel has constant sign on $F'_Q$.
Taking $r=2\diam Q$ and using $|B_r(x)|\sim|Q|$, we obtain
\begin{equation}\label{eq:half}
 H(x)\ge |T_r(f\one_{F'_Q})(x)|\gtrsim |Q|^{-1}\int_{F_Q}f .
\end{equation}
Let $G_Q:=E_Q\cap\{\xi_Q\ge3/4\}$. Since $|G_Q|\ge|Q|/8$ and the
$G_Q$ are disjoint, Lemma~\ref{lem:sign} with $N=1$ gives a single
$J$ dominating $\Md(H\one_{G_Q})$ for every $Q$, with
$\norm J\le\sqrt3 K\norm H$. If $\xi_Q(x)<5/8$, the same projection
and \eqref{eq:half} on $G_Q$ imply
\begin{align*}
 J(x)\gtrsim |Q|^{-1}\int_{G_Q}H
       \gtrsim \frac{|G_Q|}{|Q|^2}\int_{F_Q}f
       \gtrsim |Q|^{-1}\int_{F_Q}f .
\end{align*}
Thus $H+J$ controls the supremum in the lemma up to a dimensional
constant. The bounds for $\norm H$ and $\norm J$ complete the proof.
\end{proof}

Recall that $X$ has the Fatou property if, whenever $0\le h_i\uparrow h$
a.e. and $\sup_i\norm{h_i}<\infty$, one has $h\in X$ and
$\norm h=\sup_i\norm{h_i}$. We first explain the iteration in this case.
The proof in Sections~\ref{signs}--\ref{last} uses only
Lemma~\ref{lem:sign} from this section.

\begin{proposition}\label{prop:fatou}
Under the assumptions of Theorem~\ref{main}, if $X$ has the Fatou
property, then $\norm{Mf}\lesssim(1+K)^6\norm f$ for every $f\in X$.
\end{proposition}

\begin{proof}
Fix finitely many cubes in a dyadic grid, take the maximal ones as
roots and fill in all descendants down to the smallest side length
under consideration. Starting at each root, stop recursively on maximal
descendants whose average of $f$ exceeds eight times that of the
current stopping cube $Q$. The stopping children are disjoint and
their total measure is at most $|Q|/8$, by summing their integrals
of $f$ (there are no children if $\int_Q f=0$). Let $\mathcal S$
consist of the roots and all stopping cubes. Let $E_Q$ be $Q$ minus
its stopping children. These sets partition the union of the roots.
With this forest fixed, for any nonnegative $h$ put
\begin{align*}
 A_k h:=\sum_{Q\in\mathcal S}\frac{\one_{E_Q}}{|Q|}
        \sum_{R\in\mathcal S_k(Q)}\int_{E_R}h,\qquad
 P_N:=\sum_{k=0}^{N-1}A_k .
\end{align*}
Here $\mathcal S_k(Q)$ consists of stopping descendants exactly $k$
edges below $Q$, with $\mathcal S_0(Q)=\{Q\}$. The input sets for
$P_N$, namely $F_Q=\bigcup_{k<N}\bigcup_{R\in\mathcal S_k(Q)}E_R$,
overlap at most $N$ times, since a point in $E_R$ has at most $N$
relevant ancestors including $R$. On $E_Q$, $P_Nh=|Q|^{-1}\int_{F_Q}h$.
Apply Lemma~\ref{finite} to $h$ with the same forest to obtain
$\|P_N\|_{X\to X}\lesssim (1+K)^2\sqrt N$ by positivity.
For $x\in E_Q$ and $i,j\ge0$ we have
\begin{align*}
 A_i A_jh(x)=\frac1{|Q|}
 \sum_{R\in\mathcal S_i(Q)}\frac{|E_R|}{|R|}
 \sum_{P\in\mathcal S_j(R)}\int_{E_P}h
 \ge \frac78 A_{i+j}h(x).
\end{align*}
Every descendant in the last term has exactly one intermediate
ancestor $R$. Each $0\le k<N$ has $\binom{k+2}{2}$ ordered decompositions
into three nonnegative integers, all smaller than $N$. Thus for
$N\ge2$ dyadic,
\begin{align*}
 P_N^3h\ge(7/8)^2\sum_{N/2\le k<N}\binom{k+2}{2} A_k h.
\end{align*}
For $N/2\le k<N$ the binomial coefficient is at least $N^2/8$.
By positivity and the ideal property,
\begin{align*}
 \left\|\sum_{N/2\le k<N}A_k h\right\|_X
 &\lesssim N^{-2}\|P_N^3h\|_X
 \lesssim (1+K)^6N^{-1/2}\norm h.
\end{align*} Summing in dyadic $N$ and adding
$A_0$ yields a uniform bound for $\sum_k A_k$. On $E_Q$ this sum
applied to $f$ equals the average of $f$ on $Q$. Every cube of the
forest containing such a point has average at most eight times this
value, by the stopping rule and the increase of averages along stopping
chains. Thus the maximum over the original finite collection has a
uniform norm bound. Exhaust the countable grid by increasing finite
collections and apply the Fatou property to their maxima. Only the
maxima over the original collections need to increase.

For completeness, at side length $2^k$ take the grids of cubes
$2^k([0,1)^n+m+(-1)^k a)$, where $m\in\mathbb Z^n$ and each
$a\in\{0,1/3,2/3\}^n$ is fixed across all scales. The grids are nested
because $3a\in\mathbb Z^n$. Choose $6r<2^k\le12r$. In each coordinate
the three sets of boundary points are separated by $2^k/3>2r$,
so a shift can be chosen with no boundary meeting the projection
of $B_r(x)$. Thus a cube of volume comparable to $|B_r(x)|$ in one
of these $3^n$ grids contains the ball. Summing the finitely many dyadic bounds completes
the proof of Proposition~\ref{prop:fatou}.
\end{proof}

\section{Simultaneous Estimates on Countable Families}\label{signs}

We now turn to the proof of Theorem~\ref{main} without assuming the
Fatou property. The passage from finite maxima to the full maximal
function at the end of Section~\ref{fatou} requires a different
argument. We shall construct a function in $X$ which dominates $Mf$
by means of an absolutely convergent series in $X$.

We begin with a consequence of completeness and the ideal property.
If $u_i\ge0$ in $X$ and $\sum_i\norm{u_i}<\infty$, the partial sums
$S_m$ converge in norm to some $S\in X$ by completeness. Since $|\operatorname{Im} S|\le |S-S_m|$ a.e., $S$ is real. For $l\ge m$ we have $(S_m-S)_+\le |S_l-S|$ a.e. Taking norms and letting
$l\to\infty$ gives $S\ge S_m$ a.e. for all $m$ on a common set of
full measure. Therefore the pointwise sum $s$ satisfies $0\le s\le S$
a.e. and belongs to $X$. Since $0\le S-s\le S-S_m$, the ideal property
implies $s=S$ a.e. This proves
\begin{equation}\label{series}
 \left\|\sum_i u_i\right\|_X\le\sum_i\norm{u_i}.
\end{equation}
We will use \eqref{series} only for absolutely summable series in $X$.

\subsection{The level sets of the maximal function}\label{sub:U}
Fix $0\le f\in X$ with $f\ne0$ and put $U:=Mf$.
First we control the averages at infinity.
Let $L:=\limsup_{r\to\infty}|B_r(0)|^{-1}\int_{B_r(0)}f$.
For fixed $x$ the same limsup is obtained with $B_r(x)$, since
$B_{r-|x|}(0)\subset B_r(x)\subset B_{r+|x|}(0)$ for $r>|x|$ and
$(r\pm|x|)^n/r^n\to1$. For $g_i(y):=f(y)\operatorname{sgn}(y_i)$, summing the
$i$th components of $T_rg_i(x)$ gives an integrand bounded below by
$f(y)/2$ outside a ball depending only on $x,n$. Indeed,
$\sum_i(y_i-x_i)\operatorname{sgn}(y_i)\ge |y|-\sqrt n|x|$.
Since $|y-x|\le |y|+|x|$, the lower bound holds whenever
$|y|\ge (2\sqrt n+1)|x|$ and $y\ne x$.
The integral over the exceptional ball divided by $|B_r(x)|$ tends to
zero. Hence
\begin{equation}\label{tail}
 L\le 2\sum_{i=1}^n\Md g_i(x),\qquad \norm{L\one_{\Rn}}\le 2nK\norm f .
\end{equation}
The pointwise bound first gives $L<\infty$ since the right side is
finite a.e. The norm bound then follows by solidity. For almost every
$x$, small-radius averages remain bounded by differentiation, averages
on compact subintervals of $(0,\infty)$ are bounded by local
integrability, and large-radius averages are eventually bounded by $L+1$. Hence $0<U<\infty$ a.e. We make no assumption that $U\in X$.

Fix a sufficiently large dimensional constant $A>1$. Write
$t_j=A^j$, $\Om_j=\{U>t_j\}$ and $D_j=\Om_j\setminus\Om_{j+1}$
for $j\in\mathbb Z$. Throughout we use $j\ge j_0$ where $j_0$ is the
least integer with $t_{j_0}>C_* L$ if $L>0$, and $j_0=-\infty$ if
$L=0$ (all integer indices are then allowed). Choose
$C_*>\max(2\cdot101^n,2^{n+2}C_{\rm w})$, where $C_{\rm w}\ge1$
is a weak $(1,1)$ constant for $M$. We use the following inequality from \cite{Grafakos}
\begin{equation}\label{eq:weak}
 |\{x\in\Rn:Mv(x)>s\}|\le C_{\rm w}s^{-1}\|v\|_1
 \qquad(v\in L^1(\Rn),\ s>0).
\end{equation}
For $j\ge j_0$ the open sets $\Om_j$ are proper. Indeed, for $x\in B_R(0)$ and $r\ge R$,
$B_r(x)\subset B_{2r}(0)$. Thus the corresponding averages are at most $2^n(L+o(1))$ as
$R\to\infty$. For smaller radii use the weak $(1,1)$ inequality on
$f\one_{B_{2R}(0)}$. Continuity of fixed-radius averages gives openness,
and for sufficiently large $R$ the preceding estimates give
\begin{align*}
 \frac{|\Om_j\cap B_R(0)|}{|B_R(0)|}
 \le \frac{C_{\rm w}}{t_j|B_R(0)|}\int_{B_{2R}(0)} f
 \le \frac{2^n C_{\rm w}}{t_j}(L+o(1))<\frac12.
\end{align*}
For $L>0$, minimality gives $t_{j_0}\le AC_*L$. Thus outside
$\bigcup_{j\ge j_0}D_j$ we have $U\le AC_*L$ a.e., also when $L=0$.

\subsection{A simultaneous lower bound}\label{sub:simultaneous}
Put $b:=20\sqrt n$. In the next lemma we require a lower bound only
on a subset of each ball or cube having a fixed proportion of its
measure. This allows us to choose signs successively for a finite
family and to retain the lower bounds in a countable family.

\begin{lemma}\label{transfer}
At each level $j\ge j_0$, let $\mathcal Q_j$ be a countable family
of pairwise disjoint balls or axis-parallel cubes. Sets are indexed
by $(j,Q)$ even if the same geometric set recurs at other levels.
Suppose
$bQ\subset\Om_{j-1}$ and $E_Q\subset Q$ is measurable with $|E_Q|\ge 7|Q|/8$.
For any integer $N\ge1$ and $0\le h\in X$, there is $0\le H\in X$
satisfying
\begin{align}
 \norm H&\lesssim K\sqrt N\,\norm h,\label{transfernorm}\\
 H(x)&\gtrsim\frac{1}{|Q|}\int_{Q\setminus\Om_{j+2N+1}}h
 \quad\text{on some }G_Q\subset E_Q,\quad |G_Q|\gtrsim |Q|,
 \label{transferlower}
\end{align}
simultaneously for all $Q\in\mathcal Q_j$ and all $j$.
\end{lemma}
\begin{proof}
We divide the proof into three steps.

\smallskip
\noindent\textbf{Step 1.} At a fixed level, color the sets with a bounded number of colors so
that if $Q'$ is at least as large in diameter as $Q$ and intersects
$bQ$, the two distinct sets have different colors. Indeed, only
boundedly many disjoint sets that large can meet $bQ$, by packing
balls of radius comparable to $\diam Q$ inside them near $bQ$.
More explicitly, shrink each such $Q'$ about a point in $Q'\cap bQ$
by the factor $\diam Q/\diam Q'$. These disjoint copies have diameter
$\diam Q$, volume $\gtrsim(\diam Q)^n$, and lie in a common ball of
radius $O_n(\diam Q)$. Ties in diameter have the same packing bound
in either direction. Color finite subfamilies in decreasing size and
pass to a diagonal subsequence on which the color of each fixed set
is eventually constant. Reuse the colors at every level.

\smallskip
\noindent\textbf{Step 2.} Fix one color, put $m=2N+2$, and set $F_Q=Q\setminus\Om_{j+2N+1}$.
Bisect $Q$ perpendicular to $e_1$ and retain the part $F'_Q$ carrying at least half its $h$-mass.
For $a=0,\ldots,m-1$, put
\begin{align*}
 u_a=\sum_{j\equiv a\pmod m}\ \sum_{Q\in\mathcal Q_j}
       s_Q\one_{F'_Q},
 \qquad s_Q\in\{-1,1\},
\end{align*}
where only the chosen color is used. Within a residue the summands
are pointwise disjoint a.e. Indeed
$F_Q\subset\Om_{j-1}\setminus\Om_{j+2N+1}$, and the corresponding
integer layers $j-1,\ldots,j+2N$ are disjoint for levels differing
by at least $m$. Thus $|u_a|\le1$.

We claim the signs can be chosen so that
$\Md(hu_a)\gtrsim |Q|^{-1}\int_{F_Q} h$ on a subset of $E_Q$ of measure at least $|Q|/8$
whenever $j\equiv a\pmod m$. First consider finitely many indices and
sets. Process higher levels first, and at each level process smaller
diameters first. At $x\in Q$ use radius $2\diam Q$, so the testing
ball lies in $bQ$ for balls and for cubes. Future sets at that level
miss the testing ball by coloring. For any future level $j'$ in the
same residue we have $j'+2N+1\le j-1$. Thus its input vanishes on
$\Om_{j-1}$, which contains the testing ball. This proves that none
of the future choices affect the test at this particular radius.

On the side opposite $F'_Q$ remove a central strip of sufficiently
small relative width depending only on $n$. The remaining portion of
$E_Q$ has measure at least $|Q|/4$, since the strip can be chosen
to have measure at most $|Q|/8$. There the first component of the
contribution of $h\one_{F'_Q}$ has magnitude at least
$\gamma_n|Q|^{-1}\int_{F_Q}h$ for a dimensional $\gamma_n>0$. In more detail, for the earlier signs put
$v(x)=T_{2\diam Q}(hu_a^{\rm prev})(x)$, where $u_a^{\rm prev}$
is the partial sum already chosen, and let
$w(x)=T_{2\diam Q}(h\one_{F'_Q})(x)$. Pointwise we have
$\max(|v+w|,|v-w|)\ge |w|$. Hence the two measurable sets where the
respective signs give the required lower bound cover the indicated
portion of $E_Q$. One fixed choice of $s_Q$ works on at least
half of it, a set of measure at least $|Q|/8$.

For a countable family exhaust by finite families and take a diagonal
subsequence along which each sign is eventually constant. Write
$u_a^{(l)}$ for the corresponding finite sums. Within each residue at
most one term is nonzero at almost every $y$, so $u_a^{(l)}\to u_a$
a.e. For each fixed $Q$ and $x\in Q$ dominated convergence on the
testing ball gives
\begin{align*}
 T_{2\diam Q}(hu_a^{(l)})(x)\longrightarrow T_{2\diam Q}(hu_a)(x).
\end{align*}
For all sufficiently large $l$ the bound holds on $G_Q^{(l)}\subset E_Q$
of measure at least $|Q|/8$. Since $|Q|<\infty$,
\begin{align*}
 |\limsup_l G_Q^{(l)}|\ge\limsup_l|G_Q^{(l)}|\ge |Q|/8 .
\end{align*}
At each point of this limsup the fixed-radius bound passes to the
limit along a subsequence. This argument does not pass a supremum
over radii through a limit or use convergence in the lattice norm.

\smallskip
\noindent\textbf{Step 3.} For each color, apply Lemma~\ref{lem:sign}
to the $m$ functions $u_0,\ldots,u_{m-1}$, taking $N$ in that lemma
equal to $m$. We obtain a single nonnegative function dominating
$\max_{0\le a<m}\Md(hu_a)$ with norm at most $\sqrt{3m}K\norm h$.
Each expectation is a finite average even when the original family is
countably infinite. Sum these functions over the bounded number of
colors. Since $m=2N+2\le4N$, this sum satisfies \eqref{transfernorm}
and \eqref{transferlower}. This finishes the proof of Lemma~\ref{transfer}.
\end{proof}

\section{An Iteration on the Level Sets of the Maximal Function}\label{levels}

Let $U$, $t_i$, $\Om_i$ and $D_i$ be as in Subsection~\ref{sub:U}.
We first apply Lemma~\ref{transfer} to Whitney cubes in $\Om_i$.
The aim is to recover, on a slightly enlarged ball, the integral of
$f$ over several higher levels. We then apply the same lemma to
balls whose averages witness the inequality $U>t_j$.

\subsection{Whitney cubes and the iteration}\label{sub:whitney}
For each nonempty $\Om_i$, $i\ge j_0$, take the maximal dyadic
cubes $Q$ satisfying $bQ\subset\Om_i$ (using closed dilates and
half-open cubes). They partition $\Om_i$, up to null sets, and
\begin{align*}
 \gamma_n b\diam Q\le\dist(Q,\Om_i^c)\le C_n b\diam Q .
\end{align*}
Indeed, arbitrarily small admissible cubes exist at every interior
point, and sufficiently large ancestors fail the condition because
$\Om_i^c$ is nonempty. The margin between $Q$ and the boundary of
$bQ$ is $(b-1)\diam Q/(2\sqrt n)\ge9\diam Q$. The parent has diameter $2\diam Q$, and its closed $b$-fold
dilate contains a point outside $\Om_i$. This proves the upper
bound. In particular,
\begin{equation}\label{density}
 |Q\cap D_i|\ge 7|Q|/8
\end{equation}
for $A$ sufficiently large. Indeed, put $d=\diam Q$, and choose
$p\in\Om_i^c$ in the closed $b$-fold dilate of the dyadic parent of
$Q$. For $z\in Q$, $|p-z|\le C_0d$ with $C_0$ depending only on $n$.
If $r\ge d$, then $B_r(z)\subset B_{(1+C_0)r}(p)$ and the average
of $f$ over $B_r(z)$ is at most $(1+C_0)^nt_i$. If $r<d$, then
$B_r(z)\subset B_{(1+C_0)d}(p)=:B^*$. Taking $A>(1+C_0)^n$,
we deduce from \eqref{eq:weak} and $U(p)\le t_i$ that
\begin{align*}
 |Q\cap\Om_{i+1}|
 &\le |\{z\in\Rn:M(f\one_{B^*})(z)>At_i\}|\\
 &\le \frac{C_{\rm w}}{At_i}\int_{B^*} f
 \le\frac{C_{\rm w}|B^*|}{A}\lesssim\frac{|Q|}{A}.
\end{align*}
This proves \eqref{density} once $A$ is large enough.

Apply Lemma~\ref{transfer} to these families with $E_Q=Q\cap D_i$,
using $bQ\subset\Om_i\subset\Om_{i-1}$. For each $N$ denote a
resulting function by $W_N h$. Keep the layers and Whitney cubes
defined by the original $f$ fixed for all inputs $h$, including each
new iterate. No linearity, monotonicity or measurability of the choice
$h\mapsto W_Nh$ is required. Integrating \eqref{transferlower}
on $G_Q\subset Q\cap D_i$ and using the disjoint decomposition
$Q\setminus\Om_{i+2N+1}=\bigcup_{\ell=i}^{i+2N}(Q\cap D_\ell)$ gives
\begin{equation}\label{local}
 \int_{Q\cap D_i}W_N h\gtrsim
       \sum_{\ell=i}^{i+2N}\int_{Q\cap D_\ell}h.
\end{equation}

\begin{lemma}\label{lem:iteration}
For any $N\in\mathbb N$, there exists a nonnegative $h_N\in X$
with $\norm{h_N}\lesssim K^3N^{3/2}\norm f$ such that for all
$j\ge j_0$ and all $B=B_r(x)$ with $x\in D_j$,
\begin{equation}\label{gain}
 \sum_{i=j+1}^{j+2N}\int_{2B\cap D_i}h_N
 \gtrsim N^3 m_N(B),\qquad
 m_N(B):=\sum_{k=N}^{2N-1}\int_{B\cap D_{j+k}}f.
\end{equation}
\end{lemma}

\begin{proof}
Let $h_N:=W_N(W_N(W_N f))$. Applying \eqref{transfernorm} three
times proves the norm estimate. To obtain the lower bound,
fix $B=B_r(x)$ as in the statement. For $i\ge j+1$ we have
$x\notin\Om_i$. Every Whitney cube $Q$ at level $i$ meeting $sB$,
$s\ge1$, satisfies $9\diam Q\le\dist(Q,\Om_i^c)\le sr$.
Consequently $Q\subset(10s/9)B$. Sum \eqref{local} over these
disjoint cubes. Since they cover $sB\cap\Om_i$ and
$D_\ell\subset\Om_i$ for every $\ell\ge i$, we obtain
\begin{equation}\label{enlarge}
 \int_{(10s/9)B\cap D_i} W_N h
 \gtrsim \sum_{\ell=i}^{i+2N}\int_{sB\cap D_\ell} h.
\end{equation}
Since $(10/9)^3<2$, we may iterate this estimate three times.
Put $\lambda=10/9$ and $I_i(s,h)=\int_{sB\cap D_i}h$.
For $j<i_1\le j+2N$, taking $s=\lambda^2,\lambda,1$ successively gives
\begin{align*}
 I_{i_1}(2,h_N)
 &\gtrsim \sum_{i_2=i_1}^{i_1+2N} I_{i_2}(\lambda^2,W_N(W_N f))\\
 &\gtrsim \sum_{i_2=i_1}^{i_1+2N}\sum_{i_3=i_2}^{i_2+2N}
             I_{i_3}(\lambda,W_N f)\\
 &\gtrsim \sum_{i_2=i_1}^{i_1+2N}\sum_{i_3=i_2}^{i_2+2N}
             \sum_{\ell=i_3}^{i_3+2N} I_\ell(1,f).
\end{align*}
After summing over $i_1$, fix $\ell=j+k$ with $N\le k<2N$.
Every chain $j<i_1\le i_2\le i_3\le j+k$ occurs because each
successive gap is at most $2N$. There are $\binom{k+2}{3}\ge N^3/6$
such chains, also for $N=1$. All discarded terms are nonnegative.
This proves \eqref{gain}.
\end{proof}

\subsection{Selection of balls}\label{sub:balls}
For each $x\in D_j$, $j\ge j_0$, choose a ball $B=B_r(x)$ with
$\int_B f>t_j|B|$. Then $2bB\subset\Om_{j-1}$ by enlarging the
ball about each point of $2bB$ and taking $A>(2b+1)^n$.
Since $U(x)$ may equal $t_{j+1}$, we place the upper cutoff one
level higher and use
\begin{equation}\label{ball-density}
 |2B\setminus\Om_{j+2}|\ge 7|2B|/8 .
\end{equation}
Indeed, for $y\in2B$ averages with radius at least $2r$ are at most
$2^nU(x)\le2^nt_{j+1}$. For smaller radii use
$M(f\one_{4B})(y)$ and the weak $(1,1)$ bound to obtain
$|2B\cap\Om_{j+2}|\le C_{\rm w}2^n|2B|/A$, provided $A>2^n$.
Choose $A$ once and for all so that \eqref{density} holds and
$A>\max\{(2b+1)^n,8\cdot2^n C_{\rm w}\}$.

For each $j\ge j_0$ we select three countable families
$\mathcal B_j^{(1)},\mathcal B_j^{(2)},\mathcal B_j^{(3)}$
from the balls so chosen. For each fixed $j$ and $a$, the balls
$2B$, $B\in\mathcal B_j^{(a)}$, are pairwise disjoint, and
\begin{equation}\label{eq:cover}
 D_j\subset\bigcup_{a=1}^3\ \bigcup_{B\in\mathcal B_j^{(a)}}10B.
\end{equation}
We give the details because the radii need not be uniformly bounded.
For fixed $j$ choose $R$ so large that all chosen balls with $r\ge R$
have $r<|x|/100$. Otherwise the average on $B_{101r}(0)$ would exceed
$t_j/101^n$, contrary to the choice of $C_*>2\cdot101^n$ and of $R$.
Group centers with $|x|<100R$ together and split the others into
annuli $2^k100R\le |x|<2^{k+1}100R$, $k\ge0$. Each group has bounded
radii. For each group apply the $5r$ covering lemma to the doubled
balls. More explicitly, for a positive upper bound $R'$ on their
radii, process the ranges $(2^{-\ell-1}R',2^{-\ell}R']$ in increasing
order of $\ell\in\mathbb Z_+$. At each stage choose a maximal disjoint
subfamily among the doubled balls disjoint from those already selected.
Such a family exists by Zorn's lemma (the union of any
chain of disjoint families is a disjoint family), and it is countable since every open ball contains
a rational point. Each omitted doubled ball meets a selected one of at
least half its radius and is therefore contained in the fivefold dilate
of that selected ball. This proves the covering assertion within each group.
For every center outside the inner group, $r<|x|/100$ also when
$r<R$. Hence $2B$ lies between radii $0.98|x|$ and $1.02|x|$.
Doubled balls from distinct annuli of the same parity are disjoint.
Combining the inner group, the even annuli and the odd annuli as
three separate families proves \eqref{eq:cover}.

\subsection{Lower bounds on the selected balls}
In the remainder of this section and in Section~\ref{last}, fix
$a\in\{1,2,3\}$ and put $\mathcal B_j=\mathcal B_j^{(a)}$ for every
$j$. All bounds are uniform in $a$.

\begin{lemma}\label{lem:diffuse}
There exists a single nonnegative function $G\in X$ with
$\norm G\lesssim(K+K^4)\norm f$ such that for every $j\ge j_0$ and
$B\in\mathcal B_j$, the function
\begin{align*}
  w_B:=\one_{2B\setminus\Om_{j+2}}\min\{G,t_j\}
\end{align*}
satisfies
\begin{equation}\label{diffuse}
 0\le w_B\le t_j,\qquad \int_{\Rn} w_B\ge c\,t_j|B|
\end{equation}
for a constant $c>0$ depending only on $n$.
\end{lemma}

\begin{proof}
For each $N=2^d$, $d\in\mathbb Z_+$, take $h_N$ from
Lemma~\ref{lem:iteration}. The families
$\mathcal Q_j=\{2B:B\in\mathcal B_j\}$ meet the hypotheses of
Lemma~\ref{transfer} because $2bB\subset\Om_{j-1}$ and
\eqref{ball-density} holds.
Apply Lemma~\ref{transfer} once more, now to $Q=2B$ with
$E_Q=2B\setminus\Om_{j+2}$ and input $h_N$, obtaining $J_N$.
Since $\bigcup_{i=j+1}^{j+2N}D_i$ is disjoint from $\Om_{j+2N+1}$,
\eqref{gain} gives
\begin{align*}
 \int_{2B\setminus\Om_{j+2N+1}}h_N
 \ge \sum_{i=j+1}^{j+2N}\int_{2B\cap D_i}h_N
 \gtrsim N^3m_N(B).
\end{align*}
Combining this with \eqref{transfernorm} and \eqref{transferlower},
we obtain
\begin{align*}
 \norm{J_N}&\lesssim K^4N^2\norm f,\\
 N^{-3}J_N&\gtrsim m_N(B)/|B|
       \quad\text{on a subset of } E_Q\text{ of measure }\gtrsim |B|.
\end{align*}
Also apply the same lemma with $N=1$ and input $f$ to obtain $J_*$,
which has the analogous lower bound for
$m_*(B)=\int_{B\cap(D_{j-1}\cup D_j)} f$. Write
\begin{align*}
 G=J_*+\sum_{N=1,2,4,\ldots}N^{-3}J_N,\qquad
 \norm G\lesssim (K+K^4)\norm f .
\end{align*}
Indeed each of the four applications of Lemma~\ref{transfer} costs at
most $C_nK\sqrt N$, giving $C_nK^4 N^2$ before multiplication by
$N^{-3}$. We may apply \eqref{series} since $\sum_{d\ge0}2^{-d}=2$.

Since $B\subset\Om_{j-1}$ and $U<\infty$ a.e., the masses $m_*(B)$
and $m_N(B)$ sum to $\int_B f$. Indeed the integer intervals
$[N,2N-1]$ with $N=2^d$ partition the positive integers. To deduce
\eqref{diffuse}, let $\nu$ run over $*$ and all dyadic $N$.
Put $p_\nu=m_\nu(B)/\int_B f$ so that $\sum_\nu p_\nu=1$.
Let $F_\nu\subset E_Q$ be the respective subsets in the lower bounds,
with $|F_\nu|\ge \beta_1|B|$. Each corresponding summand of $G$ is at least
$\beta_2 t_j p_\nu\one_{F_\nu}$, since $\int_B f>t_j|B|$. Decrease $\beta_2$
to at most one. As $\sum_\nu p_\nu\one_{F_\nu}\le1$, the sum of these
lower bounds is bounded above by both $G$ and $t_j$ and vanishes off
$E_Q$. Hence
\begin{align*}
 w_B\ge \beta_2 t_j\sum_\nu p_\nu\one_{F_\nu},\qquad
 \int_{\Rn}w_B\ge \beta_1\beta_2 t_j|B|.
\end{align*}
The subsets $F_\nu$ need not have a common intersection. This completes
the proof of Lemma~\ref{lem:diffuse}.
\end{proof}

\section{Boundedness of the Hardy--Littlewood Maximal Operator}\label{last}

Lemma~\ref{lem:diffuse} controls an integral on each doubled ball.
The remaining task is to obtain a pointwise lower bound on $10B\cap D_j$.
The distinction is important because the lattice norm may depend
on where a function is large. To this end we first produce a
mean-zero function on each doubled ball and then control the effect
of all other balls.

\begin{proof}[Proof of Theorem~\ref{main}]
It suffices to establish \eqref{eq:main-bound}. Fix $f\ge0$ as in
Subsection~\ref{sub:U} and use the notation of Section~\ref{levels}.

\smallskip
\noindent\textbf{Step 1.} We obtain a test kernel whose convolution with each
of the mean-zero functions below is constant on a suitable ball.
Fix the Lipschitz cutoff $\eta$ equal to one on $[0,12]$, linear
on $[12,16]$, and zero on $[16,\infty)$. Define $\Phi(z)=z\eta(|z|)$ and
\begin{align*}
 S_r h(x)=r^{-n}\int_{\Rn}\Phi((y-x)/r)h(y)\,dy.
\end{align*}
Writing $p(t)=t\eta(t)=-\int_t^{16}p'(s)\,ds$ for $0\le t\le16$
and applying Fubini's theorem on $B_{16r}(x)$, for $h\in L^1_{\rm loc}(\Rn)$
we obtain
\begin{align*}
 S_r h(x)
 &=-r^{-n}\int_0^{16}p'(s)
    \int_{B_{sr}(x)}\frac{y-x}{|y-x|}h(y)\,dy\,ds\\
 &=-|B_1(0)|\int_0^{16}p'(s)s^n T_{sr}h(x)\,ds .
\end{align*}
The interchange is justified by the finiteness of
$r^{-n}\|p'\|_{L^1(0,16)}\int_{B_{16r}(x)}|h|$. In particular,
\begin{equation}\label{smooth}
 |S_r h(x)|\le |B_1(0)|\int_0^{16}|p'(s)|s^n\,ds\,\Md h(x).
\end{equation}
For a selected ball $B=B_r(z)$ at level $j$, define
\begin{align*}
 a_B=\frac{\int y_1w_B(y)\,dy}{\int w_B},\qquad
 v_B(y)=\frac{y_1-a_B}{4r}w_B(y).
\end{align*}
Since $w_B$ vanishes outside $2B$ and has positive integral,
$|a_B-z_1|\le2r$. Thus $|v_B|\le w_B$ and $\int v_B=0$.
For $x\in10B$ and $y\in2B$, $|y-x|\le12r$. Using the cancellation
to replace $y_1-x_1$ by $y_1-a_B$, we find that
\begin{equation}\label{own}
 (S_r v_B(x))_1=\frac{1}{4r^{n+2}}\int_{\Rn}(y_1-a_B)^2 w_B(y)\,dy
 \ge c_0 t_j .
\end{equation}
Indeed, the slab $|y_1-a_B|\le\epsilon r$ inside $2B$ has volume at
most $C_n\epsilon |B|$ by integration in the first coordinate.
By \eqref{diffuse} its $w_B$-mass is at most half of $\int w_B$ for
$\epsilon>0$ sufficiently small, depending only on $n$. The integral
of $(y_1-a_B)^2w_B$ outside this slab is at least
$(\epsilon r)^2ct_j|B|/2$. This proves \eqref{own} with $c_0>0$
independent of the ball.

\smallskip
\noindent\textbf{Step 2.} We separate balls of comparable or larger
radii from the ball under consideration.
Fix $0<\delta<1/4$ to be chosen below. At each level color the balls
so that distinct balls $B,B'$ with $r'\ge r$ and
$2B'\cap 26B\ne\varnothing$ have different colors, and also exclude
pairs with $\delta r\le r'<r$ and $2B'\cap26B\ne\varnothing$.
A bounded number depending on $n,\delta$ suffices. In decreasing
order of radii each ball has only boundedly many earlier neighbors. Those whose doubles meet its $26$-fold dilate satisfy the packing bound of
Lemma~\ref{transfer}, and the other earlier neighbors have radius
at most $r/\delta$ and centers within $(26/\delta+2)r$.
Again pass from finite to countable families by a diagonal argument.

Split the levels further into residue classes modulo a large integer
$q\ge3$. For one color and residue form $v=\sum_B v_B$.
At one level the doubled balls are disjoint. At different levels of
this residue, $v_B$ vanishes outside $\Om_{j-1}\setminus\Om_{j+2}$,
and these bands are disjoint since $q\ge3$. Hence $\sum_B|v_B|\le G$
a.e. This proves $v\in X$ and justifies termwise integration against
the bounded compactly supported kernel by local integrability of $G$.
For $B$ of this class and $x\in10B\cap D_j$ we estimate the other
terms of $S_r v(x)$.
\begin{enumerate}
\item[(i)] If $j'\le j-q$, then $j'+2\le j-1$ and $v_{B'}$ vanishes
on $\Om_{j-1}$. Thus it contributes nothing on the integration ball
$B_{16r}(x)\subset26B\subset\Om_{j-1}$, since $2b\ge26$.
\item[(ii)] At level $j$, coloring excludes every other contributing
ball with $r'\ge\delta r$. At a higher level $j'\ge j+q$ such a contributing ball
would satisfy $2B'\cap B_{16r}(x)\ne\varnothing$, giving
\begin{align*}
 U(x)\ge (3+16/\delta)^{-n}t_{j'}>A t_j
\end{align*}
if $q$ is sufficiently large, a contradiction. Here we used the
average of $f$ on $B'$ and the inclusion
$B'\subset B_{16r+3r'}(x)\subset B_{(3+16/\delta)r'}(x)$.
\end{enumerate}

\smallskip
\noindent\textbf{Step 3.} We estimate the contribution of smaller balls.
For $B'=B_{r'}(z')$ subtract $\Phi((z'-x)/r)$ in the integral
against $v_{B'}$. By $\int v_{B'}=0$, the Lipschitz bound for $\Phi$
and $\int|v_{B'}|\le 2^nt_{j'}|B'|$,
\begin{align*}
 |S_r v_{B'}(x)|
 &\le r^{-n}\int_{2B'}
 \left|\Phi\left(\frac{y-x}{r}\right)
      -\Phi\left(\frac{z'-x}{r}\right)\right|\,|v_{B'}(y)|\,dy\\
 &\lesssim \frac{r'}{r}\frac{t_{j'}|B'|}{r^n}
 \le \frac{r'}{r}\frac{1}{r^n}\int_{B'} f .
\end{align*}
In each range $2^{-l-1}\delta r\le r'<2^{-l}\delta r$, $l\ge0$,
the contributing balls lie in $B_{20r}(x)$ and are pairwise disjoint.
Indeed, a contributing $B'$ is contained in $B_{16r+3r'}(x)$.
If balls of radii $r_1,r_2$ at levels $j_1<j_2$ in this range
intersected, the second would be contained in the ball of radius
$r_1+2r_2<5r_2$ centered at the first center. The maximal function
there would exceed $5^{-n}t_{j_2}>A t_{j_1}$ for $5^{-n}A^q>A$,
contradicting membership in $D_{j_1}$. At the same level disjointness
is part of the selection. Summing first within each range gives
\begin{align*}
 \sum_{B'\ne B}|S_r v_{B'}(x)|
 \le C_n\sum_{l\ge0} 2^{-l}\delta r^{-n}
      \int_{B_{20r}(x)} f
 \le C'_n\delta U(x)\le C'_n\delta A t_j .
\end{align*}
Choose $\delta$ so small that this is at most $c_0t_j/2$, then fix $q$
so that $A^{q-1}>\max\{5^n,(3+16/\delta)^n\}$. The constant $c_0$
was fixed in \eqref{own} before the coloring. The error estimate
concerns one class, so $C'_n$ is independent of the number of classes.
By \eqref{smooth}
and \eqref{own}, $\Md v(x)\gtrsim t_j\ge U(x)/A$ on $10B\cap D_j$.

\smallskip
\noindent\textbf{Step 4.} We pass to the lattice norm. By \eqref{eq:cover}
the sets $10B\cap D_j$ cover every $D_j$ with $j\ge j_0$ when we use
all three families. The number of classes is bounded solely in terms of
$n$ because $A$, $\delta$ and $q$ were chosen in that order using only
dimensional constants.
Each of the resulting functions $v$ satisfies
$\norm{\Md v}\le K\norm G\lesssim (K^2+K^5)\norm f$.
Writing $v_\alpha$ for these finitely many functions, we have
\begin{align*}
 Mf=U\le AC_* L\one_{\Rn}+C_n\sum_\alpha\Md v_\alpha
 \quad\text{a.e.}
\end{align*}
Only here do we infer $Mf\in X$, by \eqref{tail} and the ideal
property. In particular $\norm{Mf}\lesssim(K+K^2+K^5)\norm f$.
This completes the proof of Theorem~\ref{main}.
\end{proof}

\begin{remark}\label{rem:solid}
One can see the role of the ideal property directly in the construction
of Kova\v{c} \cite[p.~3]{Kovac}. For $f\in L^2(\Rn)$, let
\begin{align*}
 \|f\|_{\rm sol}:=\sup_{|g|\le |f|}\|g\|_{\mathcal B},
 \qquad
 \|g\|_{\mathcal B}:=\|P_{\le0}g\|_\infty+
     \sup_{j\ge1}\|P_jg\|_\infty+\|g\|_2,
\end{align*}
allowing infinite values. Here $P_{\le0}$ and $P_j$ are the
inhomogeneous Littlewood--Paley projections in \cite[p.~3]{Kovac}.
We claim that
\begin{align*}
 \|f\|_{\rm sol}\sim \|f\|_\infty+\|f\|_2 .
\end{align*}
Indeed, the kernels of the projections have uniformly bounded
$L^1$ norms, which gives the upper bound. For $j\ge1$ write
$P_jg=h_j*g$, where $h_j(x)=2^{jn}h(2^jx)$ for a fixed nonzero real
Schwartz function $h$. For fixed $x,j$ use
$g_{x,j}(y)=|f(y)|\operatorname{sgn}h_j(x-y)$. This is permitted
separately for each pair $(x,j)$ in the defining supremum. Since
$h_j$ and $g_{x,j}$ are in $L^2$, their convolution is continuous by
the Cauchy--Schwarz inequality and continuity of translations in $L^2$.
Thus the essential supremum controls the value at $x$ and
\begin{align*}
 \|f\|_{\rm sol}\ge |P_jg_{x,j}(x)|=(|h_j|*|f|)(x)
 \longrightarrow \|h\|_1|f(x)|
\end{align*}
at every Lebesgue point of $|f|$. Indeed $|h|$ is dominated by an
integrable radial decreasing function $C(1+|x|)^{-n-1}$, so the
Lebesgue point convergence theorem for approximate identities applies
to $|h_j|/\|h\|_1$. The $L^2$ lower bound follows by
taking $g=f$. Both maximal operators are therefore bounded on the
resulting lattice $L^2\cap L^\infty$ by the Hardy--Littlewood maximal
theorem \cite{Grafakos}. In this computation the equivalence constants
may also depend on the fixed Littlewood--Paley cutoff.
\end{remark}

\section{Reverse Separation on a Translation-Invariant Banach Space}\label{reverse}

We now consider the second question in \cite[p.~4]{Kovac}.
Throughout this section $E=\BUC(\Rn)$ and $Y=C_0(\Rn)$ are as
in the introduction. Both maximal operators send $Y$ into itself.
Their behavior on the extension of $Y$ in Theorem~\ref{thm:reverse}
will be determined by their values on the single generator $f$.

\subsection{Reduction to a single function}\label{sec:reduction}

We first show that $\Ms$ and $\Md$ preserve equivalence modulo $Y$.

\begin{lemma}\label{lem:stability}
Let $T$ be either $\Ms$ or $\Md$. Then $T(E)\subset E$,
$T(Y)\subset Y$, and
\begin{equation}\label{eq:lip}
  \unorm{Tg-Tv}\le \unorm{g-v}\qquad(g,v\in E).
\end{equation}
For $f\in E$, $a,b\in\ComplexField$, and $u\in Y$ one has
\begin{equation}\label{eq:mod}
  T(a\one+bf+u)-|b|\,Tf\in Y.
\end{equation}
\end{lemma}

\begin{proof}
For a fixed ball $B$, the difference of the mean oscillations of
$g$ and $v$ in absolute value is at most
$\avg{B}{|(g-v)-(g-v)_B|}$ by the reverse triangle inequality.
Similarly, $\big||T_rg|-|T_rv|\big|\le |T_r(g-v)|$. Taking suprema
over the radii in both orders and using cancellation of constants gives
\begin{align*}
  |Tg-Tv|\le T(g-v),\qquad T(a\one+bg)=|b|\,Tg.
\end{align*}
By \eqref{eq:dom} it suffices for \eqref{eq:lip} to bound $\Ms$.
For complex-valued $v$ the Cauchy--Schwarz inequality gives
\begin{align*}
  \avg{B}{|v-v_B|}^2
  \le \avg{B}{|v-v_B|^2}
  =\avg{B}{|v|^2}-|v_B|^2\le \unorm v^2.
\end{align*}
This proves \eqref{eq:lip}. Since $T$ commutes with translations,
\begin{align*}
  \unorm{\tau_h Tg-Tg}\le\unorm{\tau_h g-g}\longrightarrow 0
  \quad\text{as }h\to 0
\end{align*}
for $g\in E$. Hence $Tg\in E$.

Suppose that $u$ is continuous and supported in $B_R(0)$. If
$|x|>2R$, every ball centered at $x$ meeting the support of $u$ has
radius at least $|x|/2$. Consequently,
\begin{align*}
  Tu(x)\le 2\sup_{r\ge |x|/2}\avg{B_r(x)}{|u|}
  \le \frac{2^{n+1}\|u\|_1}{|B_1(0)|\,|x|^n}.
\end{align*}
In particular, $Tu\in Y$ for such $u$. For general $u\in Y$,
multiply $u$ by continuous cutoff functions equal to one on $B_R(0)$
and zero off $B_{2R}(0)$, with values in $[0,1]$. The products converge
uniformly to $u$ as $R\to\infty$. By closedness of $Y$ and \eqref{eq:lip}, we obtain $T(Y)\subset Y$. Finally, the difference
in \eqref{eq:mod} is continuous and bounded in absolute value by $Tu$.
\end{proof}

\begin{lemma}\label{lem:space}
Suppose $f\in E$ satisfies $\tau_h f-f\in Y$ for every $h\in\Rn$.
Then $Z=Y+\spn\{\one,f\}$ is closed in $E$, and translations act
strongly continuously and isometrically on $Z$. For either operator
$T$ in Lemma~\ref{lem:stability}, $T(Z)\subset Z$ if and only if
$Tf\in Z$.
\end{lemma}

\begin{proof}
For the quotient map $q:E\to E/Y$ we have
\begin{align*}
 Z=q^{-1}\bigl(\spn\{q(\one),q(f)\}\bigr).
\end{align*}
Since the span on the right-hand side is finite dimensional, it is
closed in $E/Y$. Thus $Z$ is closed in $E$. Since $\tau_h Y=Y$ and $\tau_h f-f\in Y$, we obtain
$\tau_h Z=Z$. Isometry and strong continuity follow from the uniform
norm and uniform continuity, respectively. The last assertion follows
from \eqref{eq:mod} and $f\in Z$.
\end{proof}

\subsection{A radial function with constant sharp maximal function}\label{sec:annuli}
\setlength{\abovedisplayskip}{6pt plus 2pt minus 3pt}
\setlength{\belowdisplayskip}{6pt plus 2pt minus 3pt}

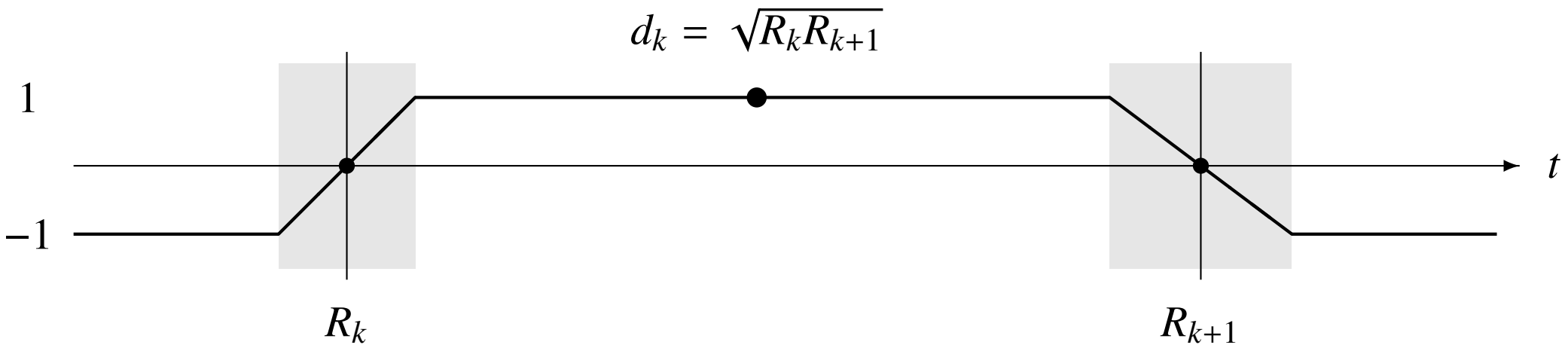
\begin{figure}[htbp]
\centering
\setlength{\unitlength}{1mm}
\begin{picture}(140,31)
  \definecolor{band}{gray}{0.90}
  \color{band}
  \put(26,7){\rule{12mm}{18mm}}
  \put(99,7){\rule{16mm}{18mm}}
  \color{black}
  \thinlines
  \put(8,16){\vector(1,0){127}}
  \put(138,16){\makebox(0,0){$t$}}
  \put(32,6){\line(0,1){20}}
  \put(107,6){\line(0,1){20}}
  \thicklines
  \put(8,10){\line(1,0){18}}
  \put(26,10){\line(1,1){12}}
  \put(38,22){\line(1,0){61}}
  \put(99,22){\line(4,-3){16}}
  \put(115,10){\line(1,0){18}}
  \put(32,16){\circle*{1.4}}
  \put(107,16){\circle*{1.4}}
  \put(68,22){\circle*{1.6}}
  \put(68,28){\makebox(0,0){$d_k=\sqrt{R_kR_{k+1}}$}}
  \put(4,22){\makebox(0,0){$1$}}
  \put(4,10){\makebox(0,0){$-1$}}
  \put(32,2){\makebox(0,0){$R_k$}}
  \put(107,2){\makebox(0,0){$R_{k+1}$}}
\end{picture}
\caption{The profile $F$ for even $k$, with the two transition layers shaded (not to scale).}
\label{fig:profile}
\end{figure}

For $k\ge 1$ set
\begin{align*}
  R_1=16,\qquad R_{k+1}=R_k^2,\qquad
  w_k=R_k^{1/2},\qquad \eps_k=(-1)^k.
\end{align*}
Let $f(x)=F(|x|)$, where
\begin{equation}\label{eq:profile}
  F(t)=
  \begin{cases}
    1, & 0\le t\le R_1-w_1,\\[2pt]
    \eps_k(t-R_k)/w_k, & R_k-w_k\le t\le R_k+w_k,\\[2pt]
    \eps_k, & R_k+w_k\le t\le R_{k+1}-w_{k+1}.
  \end{cases}
\end{equation}
The last two cases are taken for every $k\ge1$. Since
$R_{k+1}-w_{k+1}=R_k^2-R_k>R_k+w_k$ and $\eps_{k+1}=-\eps_k$,
the successive transition intervals are disjoint and the formulas
agree at their endpoints. Figure~\ref{fig:profile} illustrates the profile
between two successive zeros. Notice that $w_k\to\infty$, $w_k/R_k\to 0$
and $R_{k+1}/R_k\to\infty$.

On $[R_m-w_m,\infty)$ the slopes have modulus at most $1/w_m$.
Any bounded subinterval meets only finitely many breakpoints.
Summing the increments over the resulting partition gives the same
Lipschitz bound on the whole interval $[R_m-w_m,\infty)$. Taking $m=1$ and using the
initial constant interval gives global Lipschitz continuity. Thus $f\in E$, $\unorm f=1$,
and for $|x|>R_m+w_m+|h|$ we have
\begin{align*}
  |f(x+h)-f(x)|\le \frac{\bigl||x+h|-|x|\bigr|}{w_m}
                   \le \frac{|h|}{w_m}.
\end{align*}
As $w_m\to\infty$, this gives $\tau_h f-f\in Y$ for each fixed $h$.

Let $e_1$ be the first coordinate vector and put
\begin{equation}\label{eq:points}
  d_k=\sqrt{R_kR_{k+1}}=R_k^{3/2},\qquad
  x_k=d_ke_1,\qquad y_k=R_ke_1.
\end{equation}
Since $R_k\ge16$, we have $R_k+w_k<d_k<R_{k+1}-w_{k+1}$.
Thus $f(x_k)=\eps_k$ and $f(y_k)=0$. If $a\one+bf\in Y$, evaluation
along the even and odd subsequences of $(x_k)$ gives $a+b=a-b=0$.
Hence the sum defining $Z$ is direct, and Lemma~\ref{lem:space}
establishes the assertions about $Z$ and translations.

\begin{proposition}\label{prop:sharp}
The function defined by \eqref{eq:profile} satisfies $\Ms f(x)=1$
for every $x\in\Rn$.
\end{proposition}

\begin{proof}
Fix $x\in\Rn$, set $\rho=2^{1/n}$, and consider $B_k=B_{\rho R_k}(x)$.
Under the substitution $y=x+R_kz$ we have, for almost every
$z\in B_\rho(0)$,
\begin{align*}
  \eps_k f(x+R_kz)\longrightarrow H(z)=
  \begin{cases}
    -1,&0<|z|<1,\\
     1,&1<|z|<\rho.
  \end{cases}
\end{align*}
Indeed, $|x+R_kz|/R_k\to |z|$ and
\begin{align*}
 \frac{R_{k-1}+w_{k-1}}{R_k}\to0,\qquad
 \frac{R_k\pm w_k}{R_k}\to1,\qquad
 \frac{R_{k+1}-w_{k+1}}{R_k}\to\infty .
\end{align*}
Thus for $0<|z|<1$ the value is eventually $\eps_k\eps_{k-1}=-1$,
and for $1<|z|<\rho$ it is eventually $\eps_k^2=1$.
Since $\rho^n=2$, the two regions have equal volume. The integrands
are bounded by one. Thus the Lebesgue dominated convergence theorem
gives $\eps_k f_{B_k}\to0$ and $\avg{B_k}{|f|}\to 1$, whence
$|f_{B_k}|\to0$.
From this and Lemma~\ref{lem:stability}, it follows that
\begin{align*}
  1\ge \Ms f(x)\ge \avg{B_k}{|f-f_{B_k}|}
    \ge \avg{B_k}{|f|}-|f_{B_k}|\longrightarrow 1.
\end{align*}
This completes the proof of Proposition~\ref{prop:sharp}.
\end{proof}

\subsection{Estimates for the odd kernel}\label{sec:diamond}

Define the odd vector kernel
\begin{align*}
  \mathcal K(z)=\frac{\one_{B_1(0)}(z)}{|B_1(0)|}\frac{z}{|z|}
  \quad(z\ne 0),\qquad \mathcal K(0)=0.
\end{align*}
By the substitution $y=x+rz$ we have
\begin{align*}
  T_rf(x)=\int_{\Rn} \mathcal K(z)f(x+rz)\,dz,\qquad
  \Md f(x)=\sup_{r>0}|T_rf(x)|.
\end{align*}
Since $f$ is real-valued, we may project $T_rf(x)$ onto real unit
vectors $v$. For each real unit vector $v$, choose an orthogonal transformation
taking $e_1$ to $v$. Rotational invariance of the unit ball and
$|f|\le1$ give the uniform estimate
\begin{equation}\label{eq:cn}
  |T_rf(x)|=\sup_{|v|=1}|v\cdot T_rf(x)|
  \le \sup_{|v|=1}\int_{\Rn}|v\cdot \mathcal K(z)|\,dz=c_n .
\end{equation}

\begin{proposition}\label{prop:diamond}
At the points defined in \eqref{eq:points} one has
\begin{align*}
  \lim_{k\to\infty}\Md f(x_k)=0,\qquad
  \lim_{k\to\infty}\Md f(y_k)=c_n .
\end{align*}
\end{proposition}

\begin{proof}
We divide the proof into two steps.

\smallskip
\noindent\textbf{Step 1.} We first show that $\Md f(x_k)\to 0$ as $k\to\infty$.
To this end, we estimate $T_rf(x_k)$ uniformly in $r$. The two ratios
$R_k/d_k$ and $d_k/R_{k+1}$ tend to zero. We take $k$ sufficiently
large throughout the following three estimates.

\smallskip
\noindent\textbf{Case 1.} $0<r\le d_k/2$.
Every point of $B_r(x_k)$ has modulus in $[d_k/2,3d_k/2]$, an interval
contained in $[R_k+w_k,R_{k+1}-w_{k+1}]$. Thus $f$ is constant on the
ball and $T_rf(x_k)=0$.

\smallskip
\noindent\textbf{Case 2.} $d_k/2<r\le R_{k+1}/2$.
Since $d_k+R_{k+1}/2<R_{k+1}-w_{k+1}$, the ball misses the next
transition layer. Subtracting $\eps_k$ from $f$ leaves a contribution
only from $B_r(x_k)\cap B_{R_k+w_k}(0)$. Comparing volumes yields
\begin{align*}
  |T_rf(x_k)|\le 2\left(\frac{R_k+w_k}{r}\right)^n
   \le 2\left(\frac{2(R_k+w_k)}{d_k}\right)^n\longrightarrow 0.
\end{align*}

\noindent\textbf{Case 3.} $r>R_{k+1}/2$.
Evenness of $f$ gives $T_rf(0)=0$. A change of variables in
$T_rf(x_k)$ followed by subtraction of $T_rf(0)$ gives
\begin{align*}
 T_rf(x_k)-T_rf(0)
  &=\int_{\Rn}\big[\mathcal K(z-x_k/r)-\mathcal K(z)\big] f(rz)\,dz .
\end{align*}
It follows that
\begin{align*}
  |T_rf(x_k)|
  &\le \int_{\Rn}|\mathcal K(z-x_k/r)-\mathcal K(z)|\,dz\\
  &\le \sup_{|h|\le 2d_k/R_{k+1}}\|\mathcal K(\cdot-h)-\mathcal K\|_1
      \longrightarrow 0
\end{align*}
by continuity of translations in $L^1$. Together the three bounds
prove the first limit.

\smallskip
\noindent\textbf{Step 2.} We now prove that $\Md f(y_k)\to c_n$ as $k\to\infty$.
At $y_k$ it suffices to choose a single radius $s_k=R_k^{3/4}$.
Then $w_k/s_k\to 0$ and $s_k/R_k\to 0$. For $z\in B_1(0)$,
\begin{align*}
  \frac{|R_ke_1+s_kz|-R_k}{s_k}
  =\frac{2z_1+(s_k/R_k)|z|^2}{|e_1+(s_k/R_k)z|+1}
  \longrightarrow z_1.
\end{align*}
For each $z$ with $z_1\ne 0$ the radial displacement eventually
exceeds $w_k$ in absolute value and has the sign of $z_1$. Since
$s_k=o(R_k)$, the ball meets no other transition layer. It follows
that $\eps_k f(y_k+s_kz)\to\sgn(z_1)$ almost everywhere in $B_1(0)$.
The integrands are dominated by $|\mathcal K|$, which is integrable.
For each component other than the first, reflection in the corresponding
coordinate hyperplane gives zero integral. In the first component,
$z_1\sgn(z_1)=|z_1|$. Hence dominated convergence gives
\begin{align*}
  \eps_k T_{s_k}f(y_k)\longrightarrow
  \int_{\Rn} \mathcal K(z)\sgn(z_1)\,dz=c_ne_1.
\end{align*}
The inequalities $|T_{s_k}f(y_k)|\le \Md f(y_k)\le c_n$ from
\eqref{eq:cn} prove the second limit. The argument includes $n=1$,
in which case $c_1=1$.
\end{proof}

\subsection{The exact distance to the space}\label{sec:proof}

We complete the proof of Theorem~\ref{thm:reverse} by
comparing the values of functions in $Z$ along three sequences tending
to infinity.

\begin{proof}[Proof of Theorem~\ref{thm:reverse}]
The space constructed in Subsection~\ref{sec:annuli} has all the required
structural properties. By Proposition~\ref{prop:sharp} and
\eqref{eq:mod}, $\Ms g-|b|\one\in Y$ for $g=a\one+bf+u\in Z$.
In particular, $\Ms g\in Z$, so \eqref{eq:lip} with $v=0$ gives
\eqref{eq:sharp}. Equality holds for $g=f$.

Put $D=\Md f$. For any $v=\alpha\one+\beta f+w\in Z$, with $w\in Y$,
Proposition~\ref{prop:diamond} yields the following limits as
$j\to\infty$.
\begin{align*}
 \renewcommand{\arraystretch}{1.18}
 \begin{array}{lccc}
   \hline
   \text{Sequence }(p_j)& f(p_j)& \lim_j D(p_j)&\lim_j v(p_j)\\
   \hline
   x_{2j}   &  1 & 0   & \alpha+\beta\\
   x_{2j+1} & -1 & 0   & \alpha-\beta\\
   y_j      &  0 & c_n & \alpha\\
   \hline
 \end{array}
\end{align*}
Observe that the third limit in the last column is the arithmetic mean
of the first two. In particular,
\begin{align*}
  |\alpha|=\left|\frac{(\alpha+\beta)+(\alpha-\beta)}{2}\right|
    \le \max\{|\alpha+\beta|,|\alpha-\beta|\}.
\end{align*}
Using these limits and the triangle inequality, we obtain
\begin{align*}
   \unorm{D-v}
    &\ge \max\{|\alpha+\beta|,|\alpha-\beta|,|c_n-\alpha|\}\\
    &\ge \max\{|\alpha|,|c_n-\alpha|\}\ge c_n/2.
\end{align*}
Since $0\le D\le c_n$ by \eqref{eq:cn}, the constant function
$(c_n/2)\one$ attains this lower bound. Hence
$\dist_\infty(D,Z)=c_n/2$. Finally, \eqref{eq:mod} gives
$\Md g-|b|D\in Y\subset Z$. Translation by an element of $Z$ leaves the distance to $Z$ unchanged.
If $b\ne0$, multiplication by $|b|$ maps $Z$ onto itself, and for
$b=0$ the distance is zero. Therefore
\begin{align*}
  \dist_\infty(\Md g,Z)
    =\dist_\infty(|b|D,Z)=|b|\dist_\infty(D,Z)=\frac{c_n}{2}|b|.
\end{align*}
This completes the proof of Theorem~\ref{thm:reverse}.
\end{proof}

\begin{remark}[Scope of the example]
Along the same three sequences, $|f|$ has limits $1,1,0$, violating
the arithmetic mean condition. Thus $Z$ is not even closed under
taking absolute values. The example does not address whether there
is a translation-invariant Banach space preserved by both operators
on which $\Ms$ is bounded and $\Md$ is unbounded.
\end{remark}

\begin{remark}[Choice of scales]
The proof applies to any positive sequences satisfying
\begin{align*}
  w_k\to\infty,\qquad w_k/R_k\to 0,\qquad R_{k+1}/R_k\to\infty.
\end{align*}
After discarding finitely many terms and reindexing, the layers are
disjoint. The Lipschitz bound on the tail is then
$\sup_{k\ge m}w_k^{-1}\to 0$. Taking $d_k=\sqrt{R_kR_{k+1}}$ and
$s_k=\sqrt{R_kw_k}$ gives the same limits in both propositions.
\end{remark}

\medskip
{\small\noindent\textbf{Funding}\quad
This project is partially supported by the Natural Science Foundation
of Henan Province (No.~262300421227), the National Natural Science
Foundation of China (Nos.~12301112 and~12501120), and the China
Postdoctoral Science Foundation (No.~2025M783094).\par}

\medskip
\noindent\textbf{Acknowledgements}\quad
The authors acknowledge the use of AI tools. All mathematical arguments
and proofs in the final manuscript were independently verified and
finalized by the authors, who take full responsibility for their correctness.

\pdfbookmark[1]{References}{references}

\bigskip
\noindent
\begin{minipage}{\textwidth}
Hongchao Jia and Xianjie Yan (Corresponding author)

\smallskip
School of Mathematics and Statistics, Henan University, Kaifeng 475004,
The People's Republic of China

\smallskip
\begin{tabular}{@{}l@{\enspace}l@{}}
\textit{E-mails:} & \href{mailto:hongchaojia@henu.edu.cn}{\texttt{hongchaojia@henu.edu.cn}} (H. Jia)\\
                  & \href{mailto:xianjieyan@henu.edu.cn}{\texttt{xianjieyan@henu.edu.cn}} (X. Yan)
\end{tabular}
\end{minipage}

\end{document}